\documentclass[a4paper,openany,12pt]{article}

\usepackage[  ]{geometry}
\usepackage[utf8]{inputenc}
\usepackage{amsmath,amsfonts,amsthm,amssymb}
\usepackage{mathtools}
\usepackage{mathdots}
\usepackage{mathrsfs,enumerate}

\usepackage{subcaption}
\usepackage{titlesec}
\usepackage{verbatim}
\usepackage[english]{babel}
\usepackage{bbm}  
\usepackage[dvipsnames]{xcolor} 
\usepackage{pdfpages}
\usepackage{float} 
\usepackage{tikz}
\usepackage{ifsym}
\usepackage{pgfplots, pgfplotstable}
\usepackage{caption}
\usetikzlibrary{fillbetween}
\pgfplotsset{compat=1.18}
\usetikzlibrary{external}
\usetikzlibrary{decorations.markings, arrows.meta}
\usepgfplotslibrary{fillbetween}
\usetikzlibrary{intersections,patterns,calc}
\usepackage[nottoc]{tocbibind}
\usepackage{graphicx}

\usepackage{emptypage} 
\usepackage{fancyhdr}

\theoremstyle{definition}
\newtheorem{definiz}{Definition}[section]

\newtheorem{oss}{Remark}[section]

\DeclareMathOperator{\supp}{supp}

\newcount\colveccount
\newcommand{\colvec}[1]{%
	\global\colveccount#1
	\begin{pmatrix}
		\colvecnext
	}
	\def\colvecnext#1{%
		#1%
		\global\advance\colveccount-1
		\ifnum\colveccount>0
		\\
		\expandafter\colvecnext
		\else
	\end{pmatrix}
	\fi
}

\usepackage[expansion=false]{microtype}
\usepackage{listings}
\usepackage{stmaryrd}
\usepackage{hyperref}
\usepackage{braket}
\usepackage{epstopdf}
\usepackage{bm}
\usepackage{adjustbox,xcolor}
\usepackage{tikz-cd}
\usepackage{cancel}
\usepackage{ragged2e}
\usepackage{pgfplots}
\usepackage{yfonts}

\definecolor{mygray}{gray}{0.8}

\usepackage[backend=biber]{biblatex}
\usepackage{stmaryrd}
\newtheorem{lemma}{Lemma}[section]
\newtheorem{theorem}{Theorem}[section]

\newcommand\wrt{\,\mathrm{d}}

\title{\textbf{Uniqueness of the Zero
    Relaxation Limit for the Aw--Rascle--Zhang Traffic Flow Model}}
\author{Graziano Guerra\thanks{Dipartimento di Matematica e
    Applicazioni, Università di Milano Bicocca, Milano, Italy. E-mail:
    graziano.guerra@unimib.it} \: Davide Meroni\thanks{Dipartimento di
    Matematica e Applicazioni, Università di Milano Bicocca, Milano,
    Italy. E-mail: d.meroni11@campus.unimib.it} } \date{}
\begin{document}
	
	\maketitle

        \textbf{Abstract.} We study the zero relaxation limit of the
        Aw--Rascle--Zhang (ARZ) traffic flow model with relaxation,
        written in Lagrangian coordinates. For initial data with
        bounded total variation and values in an invariant domain,
        with no smallness assumption, we prove that the whole family
        of solutions converges, as the relaxation parameter tends to
        zero, to the unique Kru\v{z}kov entropy solution of the limit
        scalar conservation law. Previously, convergence to a weak
        solution of the limit equation was known for a convex
        pressure. We do not assume any convexity of the
        pressure. Moreover the limit flux may have inflection points, and
        a single entropy inequality does not select the limit. The
        proof combines a wave-front tracking scheme with time
        splitting, where the pressure is replaced by a piecewise linear
        interpolation on a grid that is renewed at every time step,
        with a family of entropy--entropy flux pairs for the relaxation
        system. These pairs are defined on the whole invariant domain
        and, at equilibrium, reduce to all the convex entropies of the
        limit equation.

	\


	\


	\section{Introduction}

A general relaxation system has the form
\begin{equation}\label{sistema con rilasssamento generico}
\begin{cases}
\partial_t U+\partial_x F_1(U,V)=0, \\[0.3pt]
\partial_t V+\partial_x F_2(U,V)= \dfrac{R\left(U,V\right)}{\delta},
\end{cases}
\end{equation}
where $\delta>0$ is the relaxation parameter and the equation $R(U,V)=0$ implicitly defines
the equilibrium manifold $V=G(U)$. As $\delta\to0$, one formally expects the solutions
$(U_\delta,V_\delta)$ to converge to $(U,G(U))$, where $U$ solves the equilibrium system
\begin{equation}\label{sistema rilassato generico}
\partial_t U+\partial_x F_1(U,G(U))=0;
\end{equation}
see, for instance, \cite{chen1994hyperbolic}. Making this
singular limit rigorous is a difficult problem. For initial data with bounded total
variation, the existence of the zero relaxation limit has been established for several
classes of systems under the sub-characteristic condition introduced
in~\cite{chen1994hyperbolic}; see, for instance, \cite{amadori2010global1,
  amadori2001global2, bianchini2001glimm, bressan2000bv,
  dafermos2015asymptotic, dafermos2019uniqueness, goatin2019zero,
  lattanzio1999zero, li2000global, luo1998bv, luo2000global,
  natalini1996convergence, shen1999zero}.

The uniqueness of the limit is much less understood. Every strictly convex entropy of the
equilibrium equation can be extended to a convex entropy of the relaxation system, but in
general only in a neighborhood of the equilibrium manifold. Within such a neighborhood, the
limit satisfies the corresponding entropy inequality~\cite{chen1994hyperbolic}. When the
equilibrium flux is convex, one such inequality is enough to single out the entropy
solution. When it is not convex, the entropy inequality must hold for a whole family of
convex entropies, and the common neighborhood where the corresponding entropies of the
relaxation system are defined may shrink to a single
point~\cite[Section~16.7]{dafermos2016hyperbolic}, \cite{dafermos2019uniqueness}. As a
consequence, the uniqueness of the zero relaxation limit has been established only for
a few specific systems; see, for example, \cite{bianchini2001glimm, bressan2000bv,
  dafermos2019uniqueness, natalini1996convergence}.

In this paper we address this question for the Aw--Rascle--Zhang traffic flow
model~\cite{aw2000resurrection, zhang2002non} with relaxation. In Lagrangian coordinates the
model reads
\begin{equation}\label{sistema con rilassamento}
\begin{cases}
\partial_{t}\tau - \partial_{x}v\left(\tau,w\right) = 0 ,\\[0.25pt]
\partial_{t}w = \dfrac{{V}(\tau) - v\left(\tau,w\right)}{\delta},
\end{cases}
\end{equation}
where $\tau$ is the specific volume (the space occupied by a single car), $w$ is the
Lagrangian marker describing the behaviour of the drivers, $v(\tau,w) = w - p(\tau)$ is the
speed of the cars and $V$ is the equilibrium speed. We assume
${V},{p} \in \mathcal{C}^2$ with
\begin{equation}
\label{genuina non linearita}
p(\tau) > 0,\qquad p^{\prime}(\tau) < 0,\qquad V' \left(\tau\right)>0,
\end{equation}
so that the speed increases with the specific volume, both in the ARZ model and in the
limit equation, as is usual in traffic flow modeling; see
\cite[Introduction]{goatin2019zero}. We do \emph{not} assume the usual convexity condition
$p''>0$. Finally, we work under the sub-characteristic condition~\cite{chen1994hyperbolic}
\begin{equation}\label{condizione subcaratteristica}
{p}^{\prime}(\tau) < -{V}^{\prime}(\tau) < 0 .
\end{equation}
The equilibrium manifold of~\eqref{sistema con rilassamento} is the curve $w=f(\tau)$, with
$f\coloneqq p+V$, and the formal limit of~\eqref{sistema con rilassamento} as $\delta\to0$
is the scalar conservation law
\begin{equation}\label{rilassato intro}
\partial_t \tau + \partial_x (-{V}(\tau)) = 0,
\end{equation}
which is the Lighthill--Whitham--Richards model in Lagrangian coordinates. Since $V$ need
not be concave or convex, the flux of~\eqref{rilassato intro} may have inflection points.

The homogeneous part of~\eqref{sistema con rilassamento} has the eigenvalues $p'(\tau)$
and $0$, the second characteristic field being linearly degenerate. The corresponding
Riemann invariants are $w$ and $v=v(\tau,w)$. The system belongs to the Temple
class~\cite{temple1983systems}: shock and rarefaction curves of the same family coincide,
which considerably simplifies the analysis of wave interactions. More precisely, two states
$(\tau_l,w_l)$ and $(\tau_r,w_r)$ are joined by a wave of the first family if $w_l=w_r$, and by
a wave of the second family if $v_l=v_r$. Without the convexity of $p$, however, the first
characteristic field is not genuinely nonlinear, and the solution to a Riemann problem may
contain composite waves.

We consider the Cauchy problem for~\eqref{sistema con rilassamento} with initial condition
\begin{equation}\label{condizione iniziale tau,w}
\begin{cases}
\tau(0,\cdot)= \bar \tau(\cdot),\\
w(0,\cdot)= \bar w(\cdot),
\end{cases}
\end{equation}
where $(\bar\tau,\bar w)$ has bounded total variation, and the corresponding problem for
the limit equation,
\begin{equation}\label{problema cauchy rilassato}
	\begin{cases}
	\partial_t{\tau}+\partial_x (-{V}(\tau))=0,\\
	\tau(0, \cdot)=\bar \tau(\cdot).
	\end{cases}
\end{equation}
For a genuinely nonlinear first field, Goatin and Laurent-Brouty~\cite{goatin2019zero}
proved the existence of a weak solution $(\tau_\delta,w_\delta)$
to~\eqref{sistema con rilassamento}--\eqref{condizione iniziale tau,w}, and its convergence
in $\mathrm{L}^1_{\mathrm{loc}}$, as $\delta\to0$, to
$(\tau,f(\tau))$, where $\tau$ is a weak solution to~\eqref{problema cauchy rilassato}.
Whether $\tau$ is the entropy solution, and hence whether the limit is unique, was left
open. Our main result answers this question without any convexity assumption on $p$.

A degenerate case, with a non-concave equilibrium flux, was studied by
Li~\cite{li2003global} for Zhang's model, which corresponds to
$V=-p$. In this case the
sub-characteristic condition~\eqref{condizione subcaratteristica} fails, since $p'=-V'$: the
characteristic speed of~\eqref{rilassato intro} coincides with the first eigenvalue
of~\eqref{sistema con rilassamento}. Moreover, the second equation
of~\eqref{sistema con rilassamento} reduces to $\partial_t w=-w/\delta$, so that
$w(t,x)=\bar w(x)\,e^{-t/\delta}$, and the first one becomes a scalar balance law with a
source term that vanishes as $\delta\to0$. In~\cite{li2003global} the initial datum $\bar w$
is assumed to be Lipschitz continuous, which rules out contact discontinuities, and
Kru\v{z}kov's theory then gives both the uniqueness for fixed $\delta$ and the
identification of the limit. In the present paper $\bar w$ is only of bounded variation,
and the two equations remain coupled.

For a different traffic model, of Payne--Whitham type, Beltrán and Li~\cite{beltran2026global}
proved the convergence to the unique entropy solution for large $\mathrm{L}^\infty$ data, by
compensated compactness. In their system both characteristic fields are genuinely nonlinear,
the equilibrium flux is concave, and in Riemann invariants the homogeneous part splits into
two uncoupled Burgers equations, so that the entropies of the limit equation extend to the
whole state space.

Our main result is the following.
\begin{theorem}\label{teorema principale caso dato BV generico}
  Assume~\eqref{genuina non linearita} and~\eqref{condizione subcaratteristica}. Let
  $(\bar\tau,\bar w)$ have bounded total variation and take values in the invariant domain
  $\mathbf{E}$ defined in~\eqref{definizione dominio invarinate E}. For every $\delta>0$,
  let $(\tau_\delta,w_\delta)$ be a weak solution to~\eqref{sistema con
    rilassamento}--\eqref{condizione iniziale tau,w} obtained as a limit of the
  approximations constructed in Section~\ref{sec:wft}. Then, as $\delta\to0$,
  \begin{displaymath}
    \tau_\delta(t,\cdot)\to\tau(t,\cdot)\ \text{ for every } t\ge0,\qquad
    w_\delta(t,\cdot)\to f\left(\tau(t,\cdot)\right)\ \text{ for every } t>0,
  \end{displaymath}
  in $L^1_{loc}\left(\mathbb{R},\mathbb{R}\right)$, where $\tau$ is the unique
  Kru\v{z}kov entropy solution to~\eqref{problema cauchy rilassato}.
\end{theorem}

No smallness assumption on the total variation of the initial data is required. The whole
family converges, not just a subsequence, and the limit does not depend on the choice of
the solutions $(\tau_\delta,w_\delta)$.

The restriction to solutions obtained as limits of our approximations is only technical. For
fixed $\delta>0$, \eqref{sistema con rilassamento} is a Temple system whose source term
leaves the invariant domain unchanged, so that it generates a Lipschitz semigroup of entropy
solutions~\cite{colombo2004class}. In a forthcoming note we shall show that, for every
$\delta>0$, the entropy solution to~\eqref{sistema con rilassamento}--\eqref{condizione
  iniziale tau,w} is unique, by extending to balance laws the uniqueness criterion
of~\cite[Theorem~2.12]{colombo2026existence}, based on~\cite{bressan2023remark}, and by using
the entropy inequalities of Theorem~\ref{existence solutions relaxation system}. Then
Theorem~\ref{teorema principale caso dato BV generico} applies to any family of entropy
solutions. This is not needed for the result of the present paper.

The proof relies on two ingredients. The first one is a construction of approximate
solutions by wave-front tracking combined with time splitting, in the spirit
of~\cite{goatin2019zero}. Since $p$ is not convex, inside each region where $w$ is constant
we replace $p$ by a piecewise linear interpolation, following
Dafermos~\cite{dafermos1972polygonal}. The interpolation nodes are chosen on a grid in the
Riemann invariant $v$. No fixed set of states is invariant both under the source term,
which keeps $\tau$ and moves $v$ and $w$, and under the crossing of a contact discontinuity,
which keeps $v$ and moves $\tau$. For this reason the grid is renewed at every time step.
The fronts of the first family produced by this scheme satisfy the Oleinik condition up to
an error of order $h^2$, where $h$ is the mesh size of the grid.

The second ingredient is a family of entropy--entropy flux pairs
$(\eta_\Phi,q_\Phi)$ for~\eqref{sistema con rilassamento}, indexed by the functions
$\Phi\in\mathcal{C}^2$ with $\Phi''\ge0$. These pairs are defined on the whole invariant
domain, and we do not require them to be convex. Instead, the entropy inequalities for the
approximate solutions follow directly from the construction: from the quasi-Oleinik
property of the fronts, and from the fact that the source term always dissipates
$\eta_\Phi$. In the limit of the approximation parameters, they hold for every $\delta>0$
with no error term. On the equilibrium
manifold, $\eta_\Phi(\tau,f(\tau))$ and $q_\Phi(\tau,f(\tau))$ run through all the convex
entropy--entropy flux pairs of~\eqref{rilassato intro}. This is enough to identify the limit
as the Kru\v{z}kov solution, even when the flux has inflection points.

Most of the argument only uses that $v(\tau,w)$ is increasing in both variables. The
specific structure of the ARZ model enters in the uniform bound on the total variation,
which is the reason why we restrict our attention to the form
$v\left(\tau,w\right)= w - p\left(\tau\right)$.

Section~\ref{sec:wft} contains the whole construction: the invariant domain, the
approximate Riemann solver, the source step, the family of entropies and the wave-front
tracking algorithm, together with the corresponding uniform estimates.
In Section~\ref{sec:3} we prove the
existence of solutions to the relaxation system for fixed $\delta$
(Theorem~\ref{existence solutions relaxation system}) and the convergence of the whole
family to the entropy solution of the limit equation
(Theorem~\ref{existence relaxation limit}), which gives
Theorem~\ref{teorema principale caso dato BV generico}.

\section{Wave-front tracking approximations}
\label{sec:wft}

The relaxation curve is given by the equation
$w=f(\tau)\coloneq V(\tau)+p(\tau)$ that in Riemann invariants becomes
$w= g(v) \coloneqq v + p\left(V^{-1}(v)\right)$. The
sub-characteristic condition implies $f'(\tau)<0$, $g'(v)<0$ so that
both the inverse functions $f^{-1}$ and $g^{-1}$ are well defined.

Given two constants $0 < \check{\tau} < \hat{\tau} < +\infty$, define
$\check w \coloneqq p(\hat \tau) + V(\hat \tau)$, $\hat w \coloneqq p(\check \tau)
+V(\check \tau)$ and the invariant domain $\mathbf{E}$ as
\begin{equation}\label{definizione dominio invarinate E} 
	\begin{aligned} 
		\mathbf{E} \coloneqq \left\{ (\tau, w) \in \mathbb{R}^2 : 
        \max\left\{ p(\tau)+V(\check\tau),\check w\right\}
        \leq w\leq \min\left\{ p(\tau) + V(\hat \tau),\hat w\right\}\right\}. 
	\end{aligned} 
\end{equation}
The corresponding set $\mathbf{F}$ in Riemann invariants is given by
\begin{equation}\label{definizione dominio invarinate F} 
	\begin{aligned} 
          \mathbf{F} \coloneqq \left\{ (v, w) \in \mathbb{R}^2 : \check v \leq v\leq \hat v,\; \check w \leq w \leq \hat w \right\}, 
	\end{aligned} 
\end{equation}
where $\check v = V(\check \tau)$ and $\hat v = V(\hat \tau)$.
Note that
$\check w = p \left(\hat \tau\right) + V \left(\hat \tau\right)> V
\left(\hat \tau\right) = \hat v$.
\begin{figure}[H]
  \begin{center}
    \begin{tikzpicture}[line cap=round,line join=round,x=10cm,y=10cm,
      declare function={ v(\x) = 0.5*\x - 0.2 * pow((\x - 1.2),3) ;}, %
      declare function={ p(\x) = 2/(\x*\x);}, %
      ]
      \draw [line width=1.5pt, color=brown] (1.5,{v(1.5)+p(1.5)})--(1.65,{v(1.5)+p(1.5)}); %
      \draw [line width=1.5pt, color=brown] (1.75,{v(2)+p(2)})--(2,{v(2)+p(2)}); %
      \draw[line width=1.5pt, color=brown]
      plot[domain=1.5:1.75,samples=100] (\x,{p(\x) + v(1.5)}); %
      \draw[line width=1.5pt, color=brown]
      plot[domain=1.65:2,samples=100] (\x,{p(\x) + v(2)}); %
      \draw[line width=1.5pt, color=red]
      plot[domain=1.5:2,samples=100] (\x,{p(\x) + v(\x)}); %
      \draw (1.5,{p(1.5) + v(1.5)}) node
      [label=above left:{\textcolor{black}{$(\check \tau,\hat w)$}}]
      {}; %
      \draw (1.5,{p(1.5) + v(1.5)}) node [fill,circle,inner sep=2pt,color = brown]
      {}; %
      \draw (2,{p(2) + v(2)}) node
      [label=below right:{\textcolor{black}{$(\hat \tau,\check w)$}}]
      {}; %
      \draw (2,{p(2) + v(2)}) node [fill,circle,inner sep=2pt,color = brown]
      {}; %
      \draw (1.75,1.47) node
      [label=left:{\textcolor{red}{$f$}}] {}; 
    \end{tikzpicture}
    \begin{tikzpicture}[line cap=round,line join=round,x=20cm,y=10cm,
      declare function={ v(\x) = 0.5*\x - 0.2 * pow((\x - 1.2),3) ;}, %
      declare function={ p(\x) = 2/(\x*\x);}, %
      ]
      \draw [line width=1.5pt, color=brown] ({v(2)+p(2)-p(1.75)},{v(2)+p(2)})--({v(2)},{v(2)+p(2)}); %
     \draw [line width=1.5pt, color=brown] ({v(1.5)},{v(1.5)+p(1.5)})--({v(1.5)-p(1.65)+p(1.5)},{v(1.5)+p(1.5)}); %
      \draw[line width=1.5pt, color=brown]
      plot[domain=1.5:1.75,samples=100] ({v(1.5)},{p(\x) + v(1.5)}); %
      \draw[line width=1.5pt, color=brown]
      plot[domain=1.65:2,samples=100] ({v(2)},{p(\x) + v(2)}); %
      \draw[line width=1.5pt, color=red]
      plot[domain=1.5:2,samples=100] ({v(\x)},{p(\x) + v(\x)}); %
      \draw ({v(1.5)},{p(1.5) + v(1.5)}) node
      [label=above left:{\textcolor{black}{$(\check v,\hat w)$}}]
      {}; %
      \draw ({v(1.5)},{p(1.5) + v(1.5)}) node [fill,circle,inner sep=2pt,color = brown]
      {}; %
      \draw ({v(2)},{p(2) + v(2)}) node
      [label=below right:{\textcolor{black}{$(\hat v,\check w)$}}]
      {}; %
      \draw ({v(2)},{p(2) + v(2)}) node [fill,circle,inner sep=2pt,color = brown]
      {}; %
      \draw (0.84,1.49) node
      [label=left:{\textcolor{red}{$g$}}] {}; 
    \end{tikzpicture}
  \end{center}
  \caption{Invariant domains. On the left: the domain $\textbf{E}$ in
    the $(\tau, w)$ plane, showing the graph of the relaxation curve
    $f$. On the right: the domain $\textbf{F}$ in the Riemann
    invariants $(v, w)$ plane, showing the graph of the relaxation
    curve $g$.}
  \label{fig:fg}
\end{figure}
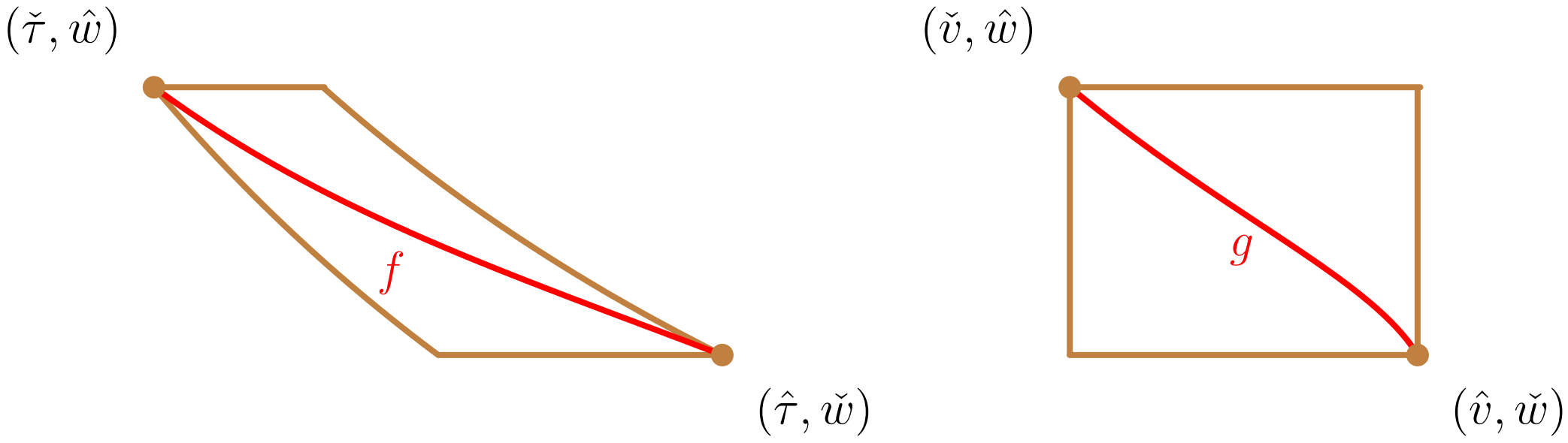

We measure the distance between two points
$U_1 = \left(v_1,w_1\right)$, $ U_2 =\left(v_2,w_2\right)$ in $\mathbb{R}^2$ as
\begin{equation}
    \label{definizione distanza}
    d \left(U_1,U_2\right)= \left|v_1-v_2\right|+ \left|w_1-w_2\right|.
\end{equation}
Given a function $U= \left(v,w\right):\mathbb{R}\to\mathbb{R}^2$ we define its total variation as 
\begin{equation}
    \label{definizione variazione totale}
    TV \left(U\right) = TV\left(v\right)
    + TV \left(w\right) = \sup \left\{\sum_{i=1}^N d \left(U \left(x_{i}\right),U \left(x_{i-1}\right)\right)\mid x_0<x_1<\cdots<x_N\right\}.
\end{equation}

\subsection{Approximate Riemann solver}
\label{sezione riemann solver}
Since we do not assume $p''>0$, the first characteristic family is
not genuinely nonlinear and the solution to a Riemann problem may
contain composite waves, i.e.\ shocks adjacent to rarefactions. Following
\cite{dafermos1972polygonal} (see also \cite[Chapter~2]{holden2015front}),
inside each region where $w$ is constant we replace the pressure $p$ by a
piecewise linear interpolation. The breakpoints are chosen on a grid in
the $v$ variable, which is the Riemann invariant that does not change
across contact discontinuities.

If $(v,w)\in\mathbf{F}$, then $p(\hat\tau)=\check w-\hat v\le w-v\le \hat w-\check v=p(\check\tau)$, so that
$\tau=p^{-1}(w-v)\in[\check\tau,\hat\tau]$. Fix constants $0<m\le M$ and $M_2\ge 0$ such that
\begin{equation}
  \label{eq:costanti p}
  m\le -p'(\tau)\le M,\qquad \left|p''(\tau)\right|\le M_2,
  \qquad\text{for all }\tau\in[\check\tau,\hat\tau].
\end{equation}

\begin{definiz}
  \label{def griglia}
  Let $h>0$. A finite set $G\subset[\check v,\hat v]$ is an
  \emph{$h$-grid} if $\check v,\hat v\in G$ and any two consecutive
  elements of $G$ differ by at most $h$.
\end{definiz}
Clearly, if $G$ is an $h$-grid and $A\subset[\check v,\hat v]$ is finite,
then $G\cup A$ is again an $h$-grid; in particular
\begin{equation}
  \label{eq:griglia base}
  G^h\coloneqq \left(h\mathbb{Z}\cap[\check v,\hat v]\right)\cup\{\check v,\hat v\}
\end{equation}
and $G^h\cup A$ are $h$-grids.

Let $G=\{v_0<v_1<\cdots<v_N\}$ be an $h$-grid and $w\in[\check w,\hat w]$.
Define $\tau_j(w)\coloneqq p^{-1}(w-v_j)$, $j=0,\ldots,N$; since $p^{-1}$
is decreasing, $\tau_0(w)>\tau_1(w)>\cdots>\tau_N(w)$. We call
$p_{G,w}:[\tau_N(w),\tau_0(w)]\to\mathbb{R}$ the continuous piecewise linear function
that coincides with $p$ at the breakpoints $\tau_j(w)$ and is affine on each
interval $[\tau_{j}(w),\tau_{j-1}(w)]$. By~\eqref{eq:costanti p} and the mean value theorem,
$v_j-v_{j-1}=p(\tau_{j-1}(w)) - p(\tau_j(w))$ implies
$0<\tau_{j-1}(w)-\tau_j(w)\le h/m$. Hence the standard interpolation estimate gives
\begin{equation}
  \label{eq:errore interpolazione}
  \left|p_{G,w}(\tau)-p(\tau)\right|\le \frac{M_2}{8m^2}\,h^2,
  \qquad \tau\in[\tau_N(w),\tau_0(w)],
\end{equation}
and every slope of $p_{G,w}$ is a difference quotient of $p$, hence lies in $[-M,-m]$.

Given an $h$-grid $G$ and two states $(v_l,w_l),\,(v_r,w_r)\in \mathbf{F}$ with
$v_l,\,v_r\in G$, we solve the Riemann problem in the following way.
Set $\tau_l=p^{-1}(w_l-v_l)$ and $\tau_m=p^{-1}(w_l-v_r)$. Both are
breakpoints of $p_{G,w_l}$. First, we connect the left state $(v_l,w_l)$ with the middle state
$(v_r,w_l)$ by waves of the first family, given by the entropy solution to the scalar
Riemann problem
\begin{equation}
  \label{eq:riemann poligonale}
  \partial_t\tau - \partial_x\left(w_l-p_{G,w_l}(\tau)\right)=0,\qquad
  \tau(0,x)=
  \begin{cases}
    \tau_l,& x<0,\\
    \tau_m,& x>0.
  \end{cases}
\end{equation}
The solution to~\eqref{eq:riemann poligonale} consists of $n$ fronts
(see~\cite[Lemma~3.1]{dafermos1972polygonal}) traveling with
increasing speed given by the appropriate Rankine-Hugoniot speed. In
particular, the $i$-th front that separates the states
$\tilde v,\;\tilde{\tilde v}\in G$ travels with speed
\begin{displaymath}
  \lambda_i
  =\frac{-\tilde{\tilde v}+\tilde v}{p^{-1}(w_l-\tilde{\tilde v})-
    p^{-1}(w_l-\tilde v)}\in[-M,-m].
\end{displaymath}
Then we connect the middle state $(v_r,w_l)$ with the right state $(v_r,w_r)$ by a
contact discontinuity of the second family traveling with speed zero.

We collect here the main properties of this Riemann solver.
\begin{enumerate}
\item All the intermediate states have the form $(v,w_l)$ with $v\in G$; hence the
  outgoing states belong to $G\times\{w_l,w_r\}$.
\item Since the speed of each front is the
  Rankine--Hugoniot speed of the original system the approximate solution so
  constructed is an exact weak solution to the system of conservation laws.
\begin{equation}
\label{sistema omogeneo}
	\begin{cases}
		\partial_{t}\tau - \partial_{x}(w - p(\tau)) = 0, \\[0.25pt]
		\partial_{t}w = 0.
	\end{cases}    
\end{equation}
\item Every front that separates the two states $\tilde
  \tau=p^{-1}\left(w_{l}-\tilde v\right)$ and $\tilde{\tilde
  \tau}=p^{-1}\left(w_{l}-\tilde {\tilde v}\right)$
  of the first family is a weak entropy solution with respect to
  $p_{G,w_l}$. More precisely, if $\varphi$ denotes the affine function interpolating
  $p$ between the left state $\tilde \tau$ and the right one $\tilde{\tilde \tau}$, then
  $\textnormal{sgn}(\tilde{\tilde \tau}-\tilde \tau)\left(\varphi(s)-p_{G,w_l}(s)\right)\le 0$ for all
  $s$ between $\tilde \tau$ and $\tilde{\tilde \tau}$. By~\eqref{eq:errore interpolazione},
  \begin{equation}
    \label{eq:quasi oleinik}
    \textnormal{sgn}(\tilde {\tilde \tau}-\tilde \tau)\left(\varphi(s)-p(s)\right)\le
    \frac{M_2}{8m^2}\,h^2,\quad \text{for all }s\text{ between }\tilde
    \tau\text{ and }\tilde {\tilde \tau}.
  \end{equation}
  Note that the endpoints of a front need not be consecutive breakpoints: a front may be a
  shock of large strength.
\item If $p$ is convex, then $p_{G,w_l}$ is convex. For
  $\tau_l>\tau_m$ the solution is then a single shock. For
  $\tau_l<\tau_m$ it is a fan of fronts joining consecutive breakpoints
  $\tilde \tau$, $\tilde{\tilde \tau}$, so
  that $|\tilde {\tilde \tau}-\tilde \tau|\le h/m$. We thus recover the solver
  used in the convex case, except that the $v$-components of intermediate states lie on
  $G$ instead of being equally spaced.
\item The shock speeds, if expressed as functions of $(\tau,w)$, do not depend on $w$
  but only on the values of $\tau$ on the two sides of the front.
\item If $U_0,\,U_1,\,\ldots,U_{n+1}$ are the consecutive constant states in the
  approximate solution to the Riemann problem, then the monotonicity
  in $v$ of the solution yields
\begin{equation}
    \label{stima forze problema di riemann}
    \sum_{i=1}^{n+1} d \left(U_i,U_{i-1}\right) = \left|v_r-v_l\right| +
    \left|w_r-w_l\right|.
\end{equation}
\end{enumerate}

\subsection{The source term}
\label{sezione sorgente}
Define the function
\begin{equation}
    \label{definizione di r}
            r\left(v,w\right)=V\left(p^{-1}(w-v)\right)-v
\end{equation}
and observe that the sub-characteristic condition implies
\begin{equation}
\label{proprieta di r}
-1< \partial_v r\left(v,w\right),\,
\partial_w r\left(v,w\right)<0\quad \text{ and }\quad
\partial_v r\left(v,w\right)+\partial_w r\left(v,w\right)=-1
\end{equation}
so that
\begin{equation}
\label{monotonia di r}
\begin{cases}
r\left(v,w\right)=0,&\text{ if and only if } w=g(v)\\
r\left(v,w\right)\left(g(v)-w\right) > 0,&\text{ for }w\not= g(v). 
\end{cases}
\end{equation}

Given a state $U^-= \left(v^-,w^-\right)\in \mathbf{F}$ and a positive time step $\Delta t>0$, we define the state $U^+= \left(v^+,w^+\right)$ as
\begin{displaymath}
        \begin{cases}
    v^+=v^- + \dfrac{\Delta t}{\delta}r\left(v^-,w^-\right)\\[12pt]
    w^+=w^- + \dfrac{\Delta t}{\delta}r\left(v^-,w^-\right).
    \end{cases}
\end{displaymath}

\begin{lemma}
\label{lemma dominio invariante}
For any $\Delta t \in \left]0,\frac{\delta}{2}\right]$, if $\left(v^-,w^-\right)\in \mathbf{F}$ then $ \left(v^+,w^+\right)\in\mathbf{F}$, moreover (see Figure~\ref{fig:fglemma}):
\begin{equation}
\label{segno uguale}
\begin{cases}
r \left(v^+,w^+\right)=\left(1 - \frac{\Delta t}{\delta}\right)
r \left(v^-,w^-\right),&\\
r\left(v^+,w^+\right)\, 
r\left(v^-,w^-\right)> 0,& \text{ if }w^-\not=g \left(v^-\right).
\end{cases}
\end{equation}
\end{lemma}
\begin{proof}
    Since $U^-\in \mathbf{F}$, we have $\check v\le v^-\le \hat v$ and 
    $\check w\le w^-\le \hat w$. Suppose $r \left(v^-,w^-\right)\le 0$
    so that $w^{+}\le w^{-}$, $v^{+}\le v^{-}$ the
    other case being similar. Then $g\left(v^{-}\right)\le w^{-}$ and
    \begin{displaymath}
      \begin{split}
        w^+-w^{-}&= \frac{\Delta t}{\delta}r\left(v^{-},w^{-}\right)
        =\frac{\Delta
        t}{\delta}\int_{g\left(v^{-}\right)}^{w^{-}}\partial_{w}r\left(v^{-},\xi\right)\wrt
                   \xi\ge-\frac{\Delta t}{\delta}\left(w^{-}-g\left(v^{-}\right)\right)\\
        &\ge-w^{-}+g\left(v^{-}\right)\ge-w^{-}+\check w.
      \end{split}
    \end{displaymath}
    Therefore $\check w \le w^{+}\le w^{-}\le \hat w$. Analogously one
    proves $\check v \le v^{+}\le \hat v$ proving $U^{+}\in\mathbf{F}$.

  Using~\eqref{proprieta di r}, compute 
    \begin{displaymath}
        \begin{split}
            r \left(v^+,w^+\right)
            &= r \left(v^-,w^-\right)\\
            &\quad+\int_0^1 \frac{\wrt}{\wrt \sigma} r \left(v^-+\sigma\frac{\Delta t}{\delta}r \left(v^-,w^-\right),
            w^-+\sigma\frac{\Delta t}{\delta}r \left(v^-,w^-\right)\right)\wrt \sigma\\
            &=r \left(v^-,w^-\right) - \frac{\Delta t}{\delta}r \left(v^-,w^-\right)\\
            &=r \left(v^-,w^-\right)\left(1 - \frac{\Delta t}{\delta}\right)
        \end{split}
    \end{displaymath}
    proving~\eqref{segno uguale} since $\left(1 - \frac{\Delta t}{\delta}\right)\ge \frac{1}{2}$. 
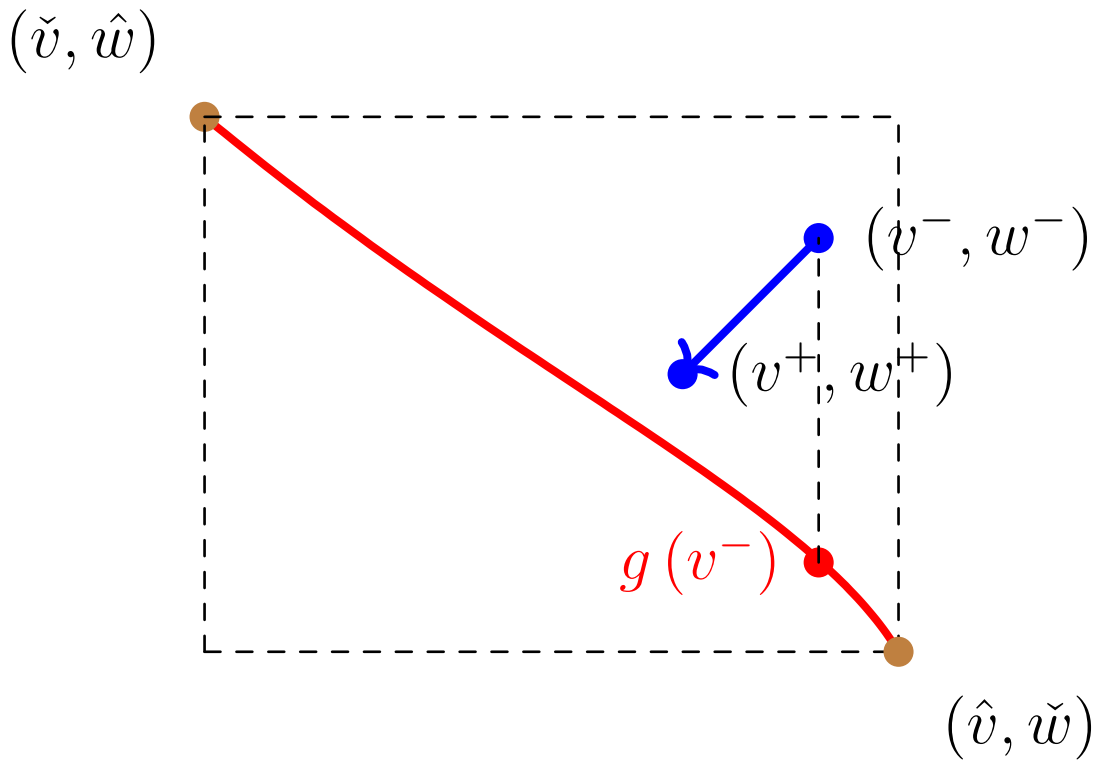
\begin{figure}[H]
  \begin{center}
    \begin{tikzpicture}[line cap=round,line join=round,x=30cm,y=15cm,
      declare function={ v(\x) = 0.5*\x - 0.2 * pow((\x - 1.2),3) ;}, %
      declare function={ p(\x) = 2/(\x*\x);}, %
      ]
      \draw[line width=1.5pt, color=blue, <-] (0.85,1.52) -- (0.88,1.58); %
      \draw[line width=1.5pt, color=red]
      plot[domain=1.5:2,samples=100] ({v(\x)},{p(\x) + v(\x)}); %
      \draw ({v(1.5)},{p(1.5) + v(1.5)}) node
      [label=above left:{\textcolor{black}{$(\check v,\hat w)$}}]
      {}; %
    \draw ({v(2)},{p(2) + v(2)}) node
      [label=below right:{\textcolor{black}{$(\hat v,\check w)$}}]
      {}; %
      \draw ({v(1.5)},{p(1.5) + v(1.5)}) node [fill,circle,inner sep=2pt,color = brown]
      {}; %
      \draw[line width=0.5pt, color=black, dashed] ({v(1.5)},{p(1.5) + v(1.5)})--({v(2)},{p(1.5) + v(1.5)}); %
      \draw[line width=0.5pt, color=black, dashed] ({v(2)},{p(2) + v(2)})--({v(2)},{p(1.5) + v(1.5)}); %
      \draw[line width=0.5pt, color=black, dashed] ({v(1.5)},{p(2) + v(2)})--({v(1.5)},{p(1.5) + v(1.5)}); %
      \draw[line width=0.5pt, color=black, dashed] ({v(1.5)},{p(2) + v(2)})--({v(2)},{p(2) + v(2)}); %
      \draw (0.88,1.58) node
      [label=right:{\textcolor{black}{$(v^-,w^-)$}}]
      {}; %
      \draw (0.85,1.52) node
      [label=right:{\textcolor{black}{$(v^+,w^+)$}}]
      {}; %
      \draw ({v(2)},{p(2) + v(2)}) node [fill,circle,inner sep=2pt,color = brown]
      {}; %
      \draw (0.88,1.58) node [fill,circle,inner sep=2pt,color = blue]
      {}; %
      \draw (0.85,1.52) node [fill,circle,inner sep=2pt,color = blue]
      {}; %
      \draw (0.88,1.437) node
      [fill,circle,inner sep=2pt,color = red,
      label=left:{\textcolor{red}{$g\left(v^{-}\right)$}}] {};
      \draw[line width=0.5pt, color=black, dashed] (0.88,1.437)--(0.88,1.58); %
    \end{tikzpicture}
  \end{center}
    \caption{Positions of $(v^-,w^-)$ and $(v^+,w^+)$ with respect to the graph of $g$ in the case $r \left(v^-,w^-\right) < 0$.}
  \label{fig:fglemma}
\end{figure}
\end{proof}

\begin{lemma}\label{lemma stime forza v,w}
For any $\Delta t \in \left]0,\frac{\delta}{2}\right]$, if
$\left(v_l^-,w_l^-\right),\;\left(v_r^-,w_r^-\right) \in
\mathbf{F}$ and 
\begin{displaymath}
\begin{split}
  \begin{pmatrix}
    v_l^+\\
    w_l^+
  \end{pmatrix}
  &=  \begin{pmatrix}
    v_l^-\\
    w_l^-
  \end{pmatrix}
+\frac{\Delta t}{\delta}\begin{pmatrix}
    1\\
    1
\end{pmatrix}r \left(v^-_l,w^-_l\right),\\ 
  \begin{pmatrix}
    v_r^+\\
    w_r^+
  \end{pmatrix}
  &=  \begin{pmatrix}
    v_r^-\\
    w_r^-
  \end{pmatrix}
+\frac{\Delta t}{\delta}\begin{pmatrix}
    1\\
    1
\end{pmatrix}r\left(v^-_r,w^-_r\right),
\end{split}
\end{displaymath}
then there exists a positive $\kappa$ such that the following inequalities hold 
\begin{equation}
\label{stime bv sorgente}
\begin{split}
    &\left|v_r^+-v_l^+\right| + \left|w_r^+-w_l^+\right|\le  
    \left|v_r^--v_l^-\right| + \left|w_r^--w_l^-\right|,    \\
    &\left|v_r^+-v_l^+\right|\le \left(1-\kappa \frac{\Delta t}{\delta}\right)
    \left|v_r^--v_l^-\right| + \frac{\Delta t}{\delta}\left|w_r^--w_l^-\right|,\\
    &\left|w_r^+-w_l^+\right|\le \left(1-\kappa \frac{\Delta t}{\delta}\right)
    \left|w_r^--w_l^-\right| + \frac{\Delta t}{\delta}\left|v_r^--v_l^-\right|.
\end{split}
\end{equation}
\end{lemma}
\begin{proof}
Since $ -\frac{1}{2}\le\frac{\Delta t}{\delta}\partial_v r \left(v,w\right),\,
\frac{\Delta t}{\delta}\partial_w r \left(v,w\right)<0$, define
$U_{l}^{-}\coloneqq\left(v_{l}^{-},w_{l}^{-}\right)$,
$U_{r}^{-}\coloneqq
\left(v_{r}^{-},w_{r}^{-}\right)$
and compute
\begin{displaymath}
\begin{split}
    \left|v_r^+-v_l^+\right| &= 
    \left|v_r^--v_l^-+\frac{\Delta t}{\delta} \left[r \left(v^-_r,w^-_r\right)-r \left(v^-_l,w^-_l\right)\right]\right|\\
    &= 
    \bigg|v_r^--v_l^-+\frac{\Delta t}{\delta} \int_0^1\partial_v 
    r \left(U^-_l+\sigma \left(U^-_r-U^-_l\right)\right)\wrt \sigma \cdot \left(v^-_r - v^-_l\right)\\
    &\qquad
    +\frac{\Delta t}{\delta} \int_0^1\partial_w 
    r \left(U^-_l+\sigma \left(U^-_r-U^-_l\right)\right)\wrt \sigma \cdot \left(w^-_r - w^-_l\right)
    \bigg|\\
    &\le
    \left|v_r^--v_l^-\right|\left(1+\frac{\Delta t}{\delta} \int_0^1\partial_v 
    r \left(U^-_l+\sigma \left(U^-_r-U^-_l\right)\right)\wrt \sigma\right)\\ 
    &\qquad+\frac{\Delta t}{\delta} \bigg|\int_0^1\partial_w 
    r \left(U^-_l+\sigma \left(U^-_r-U^-_l\right)\right)\wrt \sigma\bigg| \cdot \left|w^-_r - w^-_l\right|
    \\
\end{split}
\end{displaymath}
and analogously
\begin{displaymath}
\begin{split}
    \left|w_r^+-w_l^+\right| &\le
    \left|w_r^--w_l^-\right|\left(1+\frac{\Delta t}{\delta} \int_0^1\partial_w 
    r \left(U^-_l+\sigma \left(U^-_r-U^-_l\right)\right)\wrt \sigma\right)\\ 
    &\qquad+\frac{\Delta t}{\delta} \bigg|\int_0^1\partial_v 
    r \left(U^-_l+\sigma \left(U^-_r-U^-_l\right)\right)\wrt \sigma\bigg| \cdot \left|v^-_r - v^-_l\right|.
    \\
\end{split}
\end{displaymath}
Using~\eqref{proprieta di r}, the sum of these two inequalities
implies the first inequality in~\eqref{stime bv sorgente}.

Since $\mathbf{F}$ is compact, by~\eqref{proprieta di r} there exists a positive constant $\kappa>0$ such that 
\begin{displaymath}
    \partial_v r \left(v,w\right),\, \partial_w r \left(v,w\right)\le -\kappa,\quad
    \text{ for all } \left(v,w\right)\in \mathbf{F}.
\end{displaymath}
Since $|\partial_v r|,\, |\partial_w r| \le 1$, the other inequalities in~\eqref{stime bv sorgente} follow.

\end{proof}

\subsection{Entropies}
Given a function $\Phi\in\mathcal{C}^{2}\left(\left[\check v,\hat
    v\right];\mathbb{R}\right)$ it is easy to check that
\begin{equation}
  \label{soluzione sistema entropia}
  \begin{split}
    \eta\left(\tau,w\right)&\coloneq \int_{\hat \tau}^{f^{-1}\left(w\right)}
    \Phi'\left(V\left(\sigma\right)\right)\wrt \sigma+\int_{f^{-1}\left(w\right)}^{\tau}\Phi'\left(v\left(\sigma,w\right)\right)
                       \wrt \sigma,\\
    q\left(\tau,w\right)&\coloneq - \Phi\left(v\left(\tau,w\right)\right)
  \end{split}
\end{equation}
is an entropy--entropy flux pair for system~\eqref{sistema con
  rilassamento}, i.e. it satisfies
\begin{equation}\label{sistema entropia}
	\begin{cases}
		\partial_{\tau}q\left(\tau,w\right) = -\partial_{\tau}\eta\left(\tau,w\right) \, \partial_{\tau}v\left(\tau,w\right), \\
		\partial_{w}q\left(\tau,w\right) = -\partial_{\tau}\eta\left(\tau,w\right)\partial_{w}v\left(\tau,w\right),
	\end{cases}\qquad \text{ for any }\left(\tau,w\right)\in \mathbf{E}.
\end{equation}

\subsection{Description of the algorithm}
We employ a wave-front tracking algorithm in conjunction with a time-splitting scheme. Let $h > 0$ and $\Delta t > 0$ denote the approximation parameters associated, respectively, to the wave-front-tracking algorithm and to the time-splitting procedure. 

Given a positive bound on the total variation $\Gamma>0$,
define the domain of functions
\begin{equation}
    \label{eq:dominio}
    \mathcal{D}(\Gamma)=\left\{(v,w):\mathbb{R}\to \mathbf{F} \mid 
    TV(v) + TV(w)\le \Gamma\right\}
\end{equation}
Given an initial data $\bar U = (\bar v, \bar w)\in \mathcal{D}(\Gamma)$,
we construct an approximate solution $
U^{h, \Delta t}=\left(v^{h,\Delta t},w^{h,\Delta t}\right)$ to the relaxation system~\eqref{sistema con rilassamento} iteratively: 
\begin{enumerate}
    \item 
Pick a piecewise constant function $\bar U^{h} = (\bar v^{h} , \bar w^{h}) \in \mathcal{D}(\Gamma)$ satisfying:
\begin{equation}
    \begin{aligned}
	\textnormal{TV}(\bar v^h) &\leq \textnormal{TV}(\bar v), & \quad \| \bar v^h-\bar v \|_{\textnormal{L}^\infty} &\leq h, \\ 
	\textnormal{TV}(\bar w^h) &\leq \textnormal{TV}(\bar w), & \quad \| \bar w^h-\bar w \|_{\textnormal{L}^\infty} &\leq h.
\end{aligned}
\end{equation}
The existence of such $\bar U^h$ is provided by \cite[Lemma~2.2]{bressan2000hyperbolic} and the piecewise constant function $\bar U^h$ has a finite number of discontinuities.
\item 
For each $k\in\mathbb{N}$ define the grid of the $k$-th strip
\begin{equation}
  \label{eq:griglia striscia}
  G_k\coloneqq G^h\cup\left\{v^{h,\Delta t}(k\Delta t,x)\mid x\in\mathbb{R}\right\},
\end{equation}
with $G^h$ as in~\eqref{eq:griglia base}. Since $U^{h,\Delta t}(k\Delta t,\cdot)$ is piecewise
constant with finitely many discontinuities and takes values in $\mathbf{F}$, $G_k$ is an
$h$-grid. Solve each Riemann problem arising at each discontinuity of
$U^{h,\Delta t}(k\Delta t,\cdot)$ using the approximate Riemann solver of
Section~\ref{sezione riemann solver} relative to the grid $G_k$. For
$t \in [k\Delta t, (k+1)\Delta t)$ use the wave-front tracking method: whenever two or
more fronts meet at a point, solve the Riemann problem determined by the states
immediately to the left and to the right of that point, again with the Riemann solver
relative to $G_k$. Name $U^{h,\Delta t}(t,\cdot)$, $t \in [k\Delta t, (k+1)\Delta t )$, the
piecewise constant function so obtained. Lemma~\ref{lemma WFT striscia} below shows
that this construction can be carried out up to time $(k+1)\Delta t-$.
\item 
At the \textit{isochrone} $t = (k+1)\Delta t$, $x\in\mathbb{R}$ we define
\begin{equation}
\label{step}
    \begin{cases}
    v^+=v^- + \dfrac{\Delta t}{\delta}r\left(v^-,w^-\right)\\[12pt]
    w^+=w^- + \dfrac{\Delta t}{\delta}r\left(v^-,w^-\right)\\
    \end{cases}
    \quad
    \text{ where }\quad
    \begin{cases}
        v^-=v^{h,\Delta t}\left((k+1)\Delta t-,x\right)\\
        w^-=w^{h,\Delta t}\left((k+1)\Delta t-,x\right)\\        
        v^+=v^{h,\Delta t}\left((k+1)\Delta t,x\right)\\
        w^+=w^{h,\Delta t}\left((k+1)\Delta t,x\right)
    \end{cases}
\end{equation}
that implies in the $\tau=p^{-1}\left(w-v\right)$ variable
\begin{displaymath}
    \tau^+= p^{-1}\left(w^+-v^+\right)=p^{-1}\left(w^--v^-\right)=\tau^-, 
\end{displaymath}
hence $\tau$ is left unchanged at each time step.
Lemma~\ref{lemma dominio invariante} implies 
$ \left(v^+,w^+\right)\in \mathbf{F}$.
\end{enumerate}

\begin{oss}
  The grid $G_k$ is not fixed once and for all: it is renewed at each isochrone. No
  fixed set of states can be invariant both under the source term, which leaves $\tau$
  unchanged and moves $v$ and $w$, and under the crossing of a contact discontinuity,
  which leaves $v$ unchanged and moves $\tau$. Renewing the grid costs nothing. All the
  estimates below depend on $h$ only through the bound on the distance between
  consecutive points of $G_k$, which holds uniformly in $k$. The minimal distance
  between points of $G_k$ can be arbitrarily small, but it enters only in the proof
  that each strip contains finitely many interactions.
\end{oss}

\begin{lemma}
  \label{lemma WFT striscia}
  Fix $k\in\mathbb{N}$ and let $W_k$ be the (finite) set of values of
  $w^{h,\Delta t}(k\Delta t,\cdot)$. The construction in the strip
  $[k\Delta t,(k+1)\Delta t)\times\mathbb{R}$ is well defined, and:
  \begin{enumerate}
  \item[(a)] for every $t\in[k\Delta t,(k+1)\Delta t)$, $U^{h,\Delta t}(t,\cdot)$ is
    piecewise constant and takes values in $\mathbf{F}\cap\left(G_k\times W_k\right)$;
  \item[(b)] $w^{h,\Delta t}(t,\cdot)=w^{h,\Delta t}(k\Delta t,\cdot)$; in particular the
    contact discontinuities do not move, while the fronts of the first family travel with
    speed in $[-M,-m]$;
  \item[(c)] the strip contains only finitely many fronts and interactions;
  \item[(d)] $t\mapsto TV\left(v^{h,\Delta t}(t,\cdot)\right)+TV\left(w^{h,\Delta t}(t,\cdot)\right)$
    is non increasing on $[k\Delta t,(k+1)\Delta t)$.
  \end{enumerate}
\end{lemma}

\begin{proof}
  As long as only finitely many interactions have occurred, (a), (b) and (d) follow by
  induction on the interaction times. Indeed, at each interaction point we solve a
  Riemann problem with data in $G_k\times W_k$. By property~1 of the Riemann solver the
  outgoing states are again in $G_k\times W_k$. Every contact discontinuity is
  reproduced at the same position, and the value of $w$ is unchanged on both sides of
  it. Moreover,~\eqref{stima forze problema di riemann} and the triangle inequality show
  that the total strength of the outgoing waves does not exceed the total strength of
  the incoming ones. The states belong to $\mathbf{F}$ because the
  new values of $v$ produced by the
  solver lie between $v_l$ and $v_r$ and $\mathbf{F}$ is a rectangle.
  We are left to prove (c).

  Let $d_k>0$ be the minimal distance between distinct points of $G_k$ and
  $K\coloneqq\#G_k$. By property~1 of the Riemann solver, the solution to a Riemann
  problem contains at most $K-1$ fronts of the first family. Let $y_1<\cdots<y_L$ be the
  positions of the discontinuities of $w^{h,\Delta t}(k\Delta t,\cdot)$; by (b) they are
  the positions of the contact discontinuities in the whole strip. Set
  \begin{displaymath}
    R(x)\coloneqq 1+\#\left\{j\mid y_j<x\right\}.
  \end{displaymath}
  For $t$ in the strip that is not an interaction time, let $N(t)$ be the number of
  fronts of the first family, $x_1(t),\ldots,x_{N(t)}(t)$ their positions and
  $\Delta v_i(t)$ the jump of $v^{h,\Delta t}(t,\cdot)$ across the $i$-th one. By (a),
  $\left|\Delta v_i(t)\right|\ge d_k$. Define
  \begin{displaymath}
    \Upsilon(t)\coloneqq d_k\,N(t)+(K+1)\sum_{i=1}^{N(t)}\left|\Delta v_i(t)\right|R\left(x_i(t)\right).
  \end{displaymath}
  The function $R$ is constant between consecutive contact discontinuities, and a front
  that reaches a contact discontinuity takes part in an interaction. Hence $\Upsilon$
  changes only at interaction times. Since fronts of the first family
  have negative speed, they cross a contact discontinuity only from
  right to left, so $R$ decreases by one;
  the factor $K+1$ compensates for the at most $K-1$ new fronts.
  Therefore, reasoning as
  in~\cite[Section~14.1]{dafermos2016hyperbolic},
  it can be shown that it decreases by at least $d_k$ at every
  interaction. Since $\Upsilon\ge 0$, there are at most $\Upsilon(k\Delta t+)/d_k$
  interactions in the strip, and $N(t)\le\Upsilon(k\Delta t+)/d_k$ for all $t$. This
  proves (c).
\end{proof}

The approximate solutions have the following properties.

\begin{lemma}
    \label{variazione totale limitata}
    There exists a constant $C>0$, independent of $h$, $\Delta t$ and $\delta$, such that
    $U^{h,\Delta t}$ satisfies, for all $t\ge0$, the following uniform BV estimates.
    \begin{equation}
        \label{eq:variazione totale limitata}
\begin{split} 
        TV \left(v^{h,\Delta t} \left(t,\cdot\right)\right)
        + TV \left(w^{h,\Delta t} \left(t,\cdot\right)\right)
        &\le TV \left(\bar v\right)
        + TV \left(\bar w\right)\\
        TV \left(\tau^{h,\Delta t} \left(t,\cdot\right)\right)
        &\le C\cdot \left(TV \left(\bar v\right)+TV \left(\bar w\right)\right)
\end{split}
    \end{equation}
\end{lemma}
\begin{proof}
    The first inequality holds at $t=0$ by the choice of $\bar U^h$. It is preserved
    inside each strip by Lemma~\ref{lemma WFT striscia}~(d), and at each isochrone by
    the first inequality in~\eqref{stime bv sorgente}, applied to every pair of
    consecutive states of the piecewise constant function $U^{h,\Delta t}((k+1)\Delta t-,\cdot)$.
    Since $w^{h,\Delta t}-v^{h,\Delta t}$ takes values in $[p(\hat\tau),p(\check\tau)]$,
    where $p^{-1}$ is Lipschitz continuous with constant $C\coloneqq 1/m$
    by~\eqref{eq:costanti p}, from $\tau^{h,\Delta t}=p^{-1}\left(w^{h,\Delta t} - v^{h,\Delta t}\right)$ we have
    \begin{displaymath}
    \begin{split}
        TV\left(\tau^{h,\Delta t}(t,\cdot)\right)&\le C\cdot TV \left(w^{h,\Delta t}(t,\cdot) - v^{h,\Delta t}(t,\cdot)\right)\\
        &\le C \left(TV \left(w^{h,\Delta t}(t,\cdot)\right) + TV 
        \left(v^{h,\Delta t} \left(t,\cdot\right)\right)\right)\\
        &\le C  \left(TV \left(\bar v\right)+TV \left(\bar w\right)\right)        
    \end{split}
    \end{displaymath}
\end{proof}

 \begin{lemma}
     \label{lemma regolarita nel tempo}
     There exists a constant $C>0$ independent of $h$, $\Delta t$ and $\delta$ such that
     for any $0\le t_1 < t_2$ and $a<b$ the following inequalities hold
     \begin{align}
         \label{lipschitzianita di tau}
         \int_{\mathbb{R}} \left|\tau^{h,\Delta t}(t_2,x)
         -\tau^{h,\Delta t}(t_1,x)\right|\wrt x
         &\le C \left| t_2 - t_1\right|,\\
         \label{lipschitzianita di v}
         \int_{a}^b \left|v^{h,\Delta t}(t_2,x)
         -v^{h,\Delta t}(t_1,x)\right|\wrt x
         &\le C\left(1 + \frac{b-a}{\delta}\right) \left(\left| t_2 - t_1\right| + \Delta t\right),\\
         \label{lipschitzianita di w}
         \int_{a}^b \left|w^{h,\Delta t}(t_2,x)
         -w^{h,\Delta t}(t_1,x)\right|\wrt x
         &\le  C\left(1 + \frac{b-a}{\delta}\right)\left(\left| t_2 - t_1\right| + \Delta t\right).
     \end{align}
 \end{lemma}
 \begin{proof}
     Due to the uniform bounds on both the total variation (Lemma~\ref{variazione totale limitata}) and the propagation speed of the waves (Lemma~\ref{lemma WFT striscia}), if $t_1, t_2$ belong to the same time subinterval, say 
    \(\left[k\Delta t, (k+1)\Delta t\right[\), then standard estimates yield
    \begin{equation}
      \label{lipschitzianita nella striscia}
      \int_{\mathbb{R}} \left|z(t_2,x)-z(t_1,x)\right|\wrt x\le C\left|t_2-t_1\right|,
      \qquad z\in\left\{\tau^{h,\Delta t},v^{h,\Delta t},w^{h,\Delta t}\right\},
    \end{equation}
    with $C$ independent of $h$, $\Delta t$ and $\delta$. Since $\tau^{h,\Delta t}$ does not change across time steps, inequality~\eqref{lipschitzianita di tau} for $\tau^{h,\Delta t}$ 
    holds for any $t_1,\,t_2\ge 0$. 
     At time steps we have 
    \begin{displaymath}
    \begin{split}
        &\int_{a}^b \left|v^{h,\Delta t}(k\Delta t,x)
         -v^{h,\Delta t}(k\Delta t-,x)\right|\wrt x\\
         &\quad=
         \frac{\Delta t}{\delta}
         \int_{a}^b \left|r \left(v^{h,\Delta t}(k\Delta t-,x),w^{h,\Delta t}(k\Delta t-,x)\right)\right|\wrt x\\
         &\quad \le \frac{\Delta t}{\delta} \left(b-a\right)\left\|r\right\|_{\strut L^\infty \left(\mathbf{F},\mathbb{R}\right)}
    \end{split}
    \end{displaymath}
    so that if $N=\left\lceil\frac{t_2-t_1}{\Delta t}\right\rceil$ we can compute
    \begin{displaymath}
    \begin{split}
        &\int_{a}^b \left|v^{h,\Delta t}(t_2,x)
         -v^{h,\Delta t}(t_1,x)\right|\wrt x\\
         &\quad\le C \left(t_2-t_1\right) + N \frac{\Delta t}{\delta} \left(b-a\right)\left\|r\right\|_{\strut L^\infty \left(\mathbf{F},\mathbb{R}\right)}
         \\
         &\quad\le C \left(t_2-t_1\right) + \frac{\left(b-a\right)}{\delta} \left\|r\right\|_{\strut L^\infty \left(\mathbf{F},\mathbb{R}\right)}
         \left(|t_2 - t_1| +\Delta t\right)
    \end{split}        
    \end{displaymath}
    which proves inequality~\eqref{lipschitzianita di v}. Inequality~\eqref{lipschitzianita di w} is proved in the same way, since at each isochrone $w^{h,\Delta t}$ has the same jump as $v^{h,\Delta t}$.
 \end{proof}

Define $\Omega=]0,+\infty[\times \mathbb{R}$.

 \begin{lemma}
     \label{lemma soluzioni approssimate}
     For any $\phi\in C^1_c \left(\Omega,\mathbb{R}\right)$ there exists a constant $\tilde C_\phi$ independent of $h$, $\Delta t$ and $\delta$ but possibly dependent on $\phi$ such that
     \begin{equation}
         \label{approximate solutions estimates 1}
             \int_\Omega \left(\tau^{h,\Delta t}\partial_t \phi 
             - v^{h, \Delta t}\partial_x \phi\right)\,\wrt t\wrt x=0,
     \end{equation}
     \begin{equation}
         \label{approximate solutions estimates 2}
         \begin{split}
             &\left|\int_\Omega \left(w^{h,\Delta t}\partial_t \phi 
             + \frac{1}{\delta} r\left(v^{h,\Delta t},w^{h,\Delta t}\right)\phi\right)\,\wrt t\wrt x\right|\le \frac{\tilde C_\phi}{\delta}\Delta t.
         \end{split}
     \end{equation}
 \end{lemma}
 \begin{proof}
     Since, in the strips $[k\Delta t,(k+1)\Delta t[\times \mathbb{R}$, the approximate solutions are exact solutions to the homogeneous system~\eqref{sistema omogeneo} and since the specific volume $\tau$ is unchanged across each time step, the pair of functions $\tau^{h,\Delta t}$ and $v^{h,\Delta t}=w^{h,\Delta t}-
     p \left(\tau^{h,\Delta t}\right)$ is an exact weak solution to the first equation in~\eqref{sistema omogeneo}, proving~\eqref{approximate solutions estimates 1}.

     Fix $a,\,b,\,T$ such that the support of $\phi$ is contained in $]0,T[\times ]a,b[$ and define $N=\lceil \frac{T}{\Delta t}\rceil$.
     Since $w^{h,\Delta t}$ is constant in time inside each strip
     (Lemma~\ref{lemma WFT striscia}~(b)), integrating by parts in $t$ and using~\eqref{step}, we compute
     \begin{displaymath}
     \begin{split}
         \int_\Omega w^{h,\Delta t}\partial_t \phi\wrt t\wrt x &=
         -\sum_{k=1}^{N}
         \int_a^b \left[w^{h,\Delta t}(k\Delta t,x)-w^{h,\Delta t}(k\Delta t-,x)\right]\phi(k\Delta t,x)\wrt x\\
         &= -\frac{\Delta t}{\delta}\sum_{k=1}^{N}
         \int_a^b r\left(v^{h,\Delta t},w^{h,\Delta t}\right)(k\Delta t-,x)\phi(k\Delta t,x)\wrt x.
    \end{split}
     \end{displaymath}
Therefore
     \begin{displaymath}
     \begin{split}
         &\left|\int_\Omega\left( w^{h,\Delta t}\partial_t \phi + \frac{1}{\delta} r\left(v^{h,\Delta t},w^{h,\Delta t}\right)\phi\right)\wrt t\wrt x\right|\\ 
         &\le \frac{1}{\delta}\sum_{k=1}^{N}
         \int_{\left(k-1\right)\Delta t}^{{k\Delta t}}\int_a^b
         \Big|r\left(v^{h,\Delta t},w^{h,\Delta t}\right)(t,x)\phi( t,x)\\
         &\qquad\quad-
         r\left(v^{h,\Delta t},w^{h,\Delta t}\right)(k\Delta t-,x)\phi(k\Delta t,x)\Big|\wrt x\\
         &
         \le  \frac{\tilde C_\phi}{\delta} \Delta t. 
    \end{split}
     \end{displaymath}
     In the last inequality we used that $r$ is Lipschitz continuous and bounded on
     $\mathbf{F}$, that $\left|\phi(t,x)-\phi(k\Delta t,x)\right|\le\left\|\partial_t\phi\right\|_{L^\infty}\Delta t$,
     and that, since there is no isochrone in $\left](k-1)\Delta t,k\Delta t\right[$,
     \eqref{lipschitzianita nella striscia} gives
     $\int_a^b\left|U^{h,\Delta t}(t,x)-U^{h,\Delta t}(k\Delta t-,x)\right|\wrt x\le 2C\Delta t$
     with $C$ independent of $\delta$. Hence each of the $N\le T/\Delta t+1$ terms of
     the sum is bounded by a constant times $\Delta t^2$.
 \end{proof}

\begin{lemma}
    \label{lemma disuguaglianza entropia}
    Let $(\eta,q)$ be an
    entropy-entropy flux pair, as in \eqref{soluzione sistema
      entropia} with
    $\Phi''\left(v\right)\ge 0$ for all $v\in\left[\check v,\hat v\right]$.
    Then, setting $\eta^{h,\Delta t}=\eta \left(\tau^{h,\Delta t},w^{h,\Delta t}\right)$, $\partial_w\eta^{h,\Delta t}=
    \partial_w\eta \left(\tau^{h,\Delta t},w^{h,\Delta t}\right)$, $r^{h,\Delta t}=r \left(v^{h,\Delta
        t},w^{h,\Delta t}\right)$, $q^{h,\Delta t}=q \left(\tau^{h,\Delta t},w^{h,\Delta
        t}\right)$ we have the inequalities
    \begin{equation}
    \label{entropy app inequality}
    \begin{split}
      \int_\Omega \eta^{h,\Delta t} \,\partial_t \phi + q^{h,\Delta t} \, \partial_x \phi \wrt t\wrt x&\ge  
      - \int_\Omega \partial_w\eta^{h,\Delta t}\, \frac{r^{h,\Delta t}}{\delta}\, \phi  \wrt t\wrt x
       -\bar C_{\phi,\delta} (h^{2} + \Delta t)\\ 
      & \ge -\bar C_{\phi,\delta} (h^{2} + \Delta t). 
    \end{split}
  \end{equation}
    where $\phi$ is a test function $\phi\in C^1_c \left(]0,+\infty[\times \mathbb{R}; \mathbb{R}\right)$,
    $\phi\ge 0$, and
    $\bar C_{\phi,\delta}$ is a positive constant possibly dependent on the test function $\phi$ and on $\delta$, but independent of $h$ and $\Delta t$.
\end{lemma}
    
\begin{proof}
  Throughout the proof, $C$ denotes a positive constant that may depend on $\phi$,
  $\Phi$, $\delta$ and on the data, but not on $h$ and $\Delta t$. Fix $T>0$ and $a<b$
  such that $\supp\phi\subseteq\left]0,T\right[\times\left]a,b\right[$.

  \emph{Step 1:} Differentiating~\eqref{soluzione sistema entropia}
  and using $v\left(f^{-1}(w),w\right)=V\left(f^{-1}(w)\right)$, we get
  \begin{equation}
    \label{derivate eta}
    \partial_\tau\eta(\tau,w)=\Phi'\left(v(\tau,w)\right),\qquad
    \partial_w\eta(\tau,w)=\int_{f^{-1}(w)}^{\tau}\Phi''\left(v\left(\sigma,w\right)\right)\partial_{w}v\left(\sigma,w\right)\wrt \sigma .
  \end{equation}
  Since
  $\Phi''\left(v\left(\sigma,w\right)\right)\partial_{w}v\left(\sigma,w\right)=\Phi''\left(v\left(\sigma,w\right)\right)\ge
  0$, whenever $\partial_w\eta(\tau,w)\neq 0$, it has the sign of
  $\tau-f^{-1}\left(w\right)$, which is the sign of
  $v\left(\tau,w\right)-v\left(f^{-1}\left(w\right),w\right)$, which, in
  turn, is the sign of $-g\left(v\left(\tau,w\right)\right)+
  g\left(v\left(f^{-1}\left(w\right),w\right)\right)=-g\left(v\left(\tau,w\right)\right)+
  w$, hence~\eqref{monotonia di r} implies
  \begin{equation}
    \label{segno sorgente entropia}
    \partial_w\eta(\tau,w)\,r\left(v(\tau,w),w\right)\le 0,
    \qquad (\tau,w)\in\mathbf{E}.
  \end{equation}
  As $\phi\ge0$, \eqref{segno sorgente entropia} gives the second inequality
  in~\eqref{entropy app inequality}.
  Denote by $\sigma(\cdot,w)$ the inverse of $\tau\mapsto v(\tau,w)$. The change
  of variables $u=v(\sigma,w)$ in~\eqref{derivate eta} gives
  \begin{displaymath}
    \partial_w\eta(\tau,w)=\int_{v\left(f^{-1}(w),w\right)}^{v(\tau,w)}
    \Phi''(u)\,\frac{\partial_w v}{\partial_\tau v}\left(\sigma(u,w),w\right)\wrt u .
  \end{displaymath}
  The function $\Phi''$ is bounded, and $f^{-1}\in\mathcal{C}^1$. Moreover $v\in\mathcal{C}^2$ with
  $\partial_\tau v=-p'\ge m>0$, so $\sigma$ is $\mathcal{C}^1$ and the ratio in the integrand is
  Lipschitz continuous. Hence $\partial_w\eta$ is Lipschitz continuous on $\mathbf{E}$, and
  also as a function of $(v,w)$ on $\mathbf{F}$.

  \emph{Step 2:} By Lemma~\ref{lemma WFT striscia}, in each strip
  $U^{h,\Delta t}$ is piecewise constant with finitely many fronts and interactions. A
  standard application of the divergence theorem in each strip, followed by a sum over
  $k$, gives
  \begin{equation}
    \label{bilancio entropia}
    \begin{split}
      &\int_\Omega \eta^{h,\Delta t}\,\partial_t\phi+q^{h,\Delta t}\,\partial_x\phi\wrt t\wrt x
      =-P^{h,\Delta t}(\phi)\\
      &\qquad\qquad+\sum_{k\ge1}\int_{\mathbb{R}}\Big[\eta\left(U^{h,\Delta t}(k\Delta t-,x)\right)
      -\eta\left(U^{h,\Delta t}(k\Delta t,x)\right)\Big]\phi(k\Delta t,x)\wrt x,
    \end{split}
  \end{equation}
  where, with a slight abuse of notation, $\eta(U)$ stands for $\eta(\tau,w)$, and
  \begin{displaymath}
    P^{h,\Delta t}(\phi)\coloneqq\int_0^{+\infty}\sum_{i\in\mathcal{J}(t)}
    \Big[-\dot\gamma_i(t)\llbracket\eta\rrbracket_i+\llbracket q\rrbracket_i\Big]
    \phi\left(t,\gamma_i(t)\right)\wrt t .
  \end{displaymath}
  Here $\mathcal{J}(t)$ is the set of indices of the fronts present at time $t$,
  $\gamma_i$ is the position of the $i$-th front and $\llbracket\cdot\rrbracket_i$ denotes
  the jump across it, right value minus left value.

  \emph{Step 3:} Across a contact discontinuity
  $\dot\gamma_i=0$ and $v$ is continuous, so
  $-\dot\gamma_i\llbracket\eta\rrbracket_i+\llbracket q\rrbracket_i
  =-\llbracket\Phi(v)\rrbracket_i=0$. Consider now a front of the first family, with
  $w$ constant and $\tau_l,\tau_r$ on its two sides. By property~2 of the Riemann solver,
  its speed $\lambda=\dot\gamma_i$ is the slope of the affine function $\varphi$ that
  interpolates $p$ at $\tau_l$ and $\tau_r$. By~\eqref{soluzione sistema
    entropia}, \eqref{derivate eta}, and integrating by
  parts with $(p-\varphi)(\tau_l)=(p-\varphi)(\tau_r)=0$, we obtain
  \begin{displaymath}
    \begin{split}
      -\lambda\llbracket\eta\rrbracket_i+\llbracket q\rrbracket_i
      &=\int_{\tau_l}^{\tau_r}\Phi'\left(v\left(s,w\right)\right)\left(p'(s)-\lambda\right)\wrt s\\
      &=\int_{\tau_l}^{\tau_r}\Phi''\left(v\left(s,w\right)\right)\,p'(s)\,(p-\varphi)(s)\,\wrt s\\
      &=\int_{I}\textnormal{sgn}(\tau_r-\tau_l)\Phi''\left(v\left(s,w\right)\right)\,p'(s)\,(p-\varphi)(s)\,\wrt s,
    \end{split}
  \end{displaymath}
  where $I$ is the closed interval with endpoints $\tau_l$ and $\tau_r$.
  By~\eqref{eq:quasi oleinik},
  $\textnormal{sgn}(\tau_r-\tau_l)\,(p-\varphi)\ge-\frac{M_2}{8m^2}h^2$ on $I$, while
  $p'(s)\,\Phi''\left(v(s,w)\right)\le0$. Hence, since $s\mapsto v(s,w)$ is monotone,
  \begin{displaymath}
    \begin{split}
      -\lambda\llbracket\eta\rrbracket_i+\llbracket q\rrbracket_i
      &\le\frac{M_2}{8m^2}h^2\int_I\left|p'(s)\right|\Phi''\left(v(s,w)\right)\wrt s
      =\frac{M_2}{8m^2}h^2\left|\llbracket\Phi'(v)\rrbracket_i\right|\\
      &\le\frac{M_2}{8m^2}\left\|\Phi''\right\|_{L^\infty}h^2\left|\llbracket v\rrbracket_i\right|.
    \end{split}
  \end{displaymath}
  Summing over the fronts and using Lemma~\ref{variazione totale limitata}, we conclude
  \begin{equation}
    \label{stima produzione entropia}
    P^{h,\Delta t}(\phi)\le\frac{M_2}{8m^2}\left\|\Phi''\right\|_{L^\infty}
    \left\|\phi\right\|_{L^\infty}T\left(TV(\bar v)+TV(\bar w)\right)h^2\le C\,h^{2}.
  \end{equation}

  \emph{Step 4:} Write $U_{k}^-(x)=U^{h,\Delta t}(k\Delta t-,x)$,
  $U_{k}^+(x)=U^{h,\Delta t}(k\Delta t,x)$ and $r_{k}^-(x)=r\left(U_{k}^{-}(x)\right)$. By~\eqref{step}
  \begin{displaymath}
    \eta(U_{k}^+(x))-\eta(U_{k}^-(x))=
    \frac{\Delta t}{\delta} r_{k}^-(x)
    \int_0^1\partial_w\eta\left(U_{k}^{-}(x)+\zeta\frac{\Delta t}{\delta}
      \begin{pmatrix}
        1\\
        1
      \end{pmatrix}
    r_{k}^{-}(x)\right)\wrt\zeta .
  \end{displaymath}
  Here we used that $\tau$ is constant along the segment, so that only $\partial_w\eta$
  appears. The points where $\partial_w\eta$ is evaluated lie in $\mathbf{E}$, because they
  correspond to the segment in the rectangle $\mathbf{F}$ joining
  $U_{k}^{-}(x)$ and
  $U_{k}^{+}(x)$, and $\mathbf{F}$
  contains both endpoints by Lemma~\ref{lemma dominio
    invariante}.
  Therefore the sum
  in~\eqref{bilancio entropia} equals
  \begin{displaymath}
    -\int_\Omega\partial_w\eta^{h,\Delta t}\,\frac{r^{h,\Delta t}}{\delta}\,\phi\wrt t\wrt x
    +\mathcal{E},
  \end{displaymath}
  where
  \begin{displaymath}
    \begin{split}
      \left|\mathcal{E}\right|&\le\frac1\delta\sum_{k=1}^{N}\int_{(k-1)\Delta t}^{k\Delta t}
                      \int_a^b\int_{0}^{1}\Big|r\left(U_{k}^{-}(x)\right)\,
                      \partial_w\eta\left(U_{k}^{-}(x)+\zeta\frac{\Delta t}{\delta}
      \begin{pmatrix}
        1\\
        1
      \end{pmatrix}
    r_{k}^{-}(x)\right)\phi(k\Delta t,x)\\
      &-\left(\partial_w\eta\,r\right)\left(U^{h,\Delta t}(t,x)\right)\phi(t,x)\Big|\wrt
        \zeta\wrt x\wrt t,
    \end{split}
  \end{displaymath}
  with $N=\left\lceil\frac{T}{\Delta t}\right\rceil$.
  The functions $\partial_w\eta$ and $r$ are bounded and Lipschitz continuous on
  $\mathbf{F}$, as functions of $(v,w)$. Moreover
  $\left|\zeta\frac{\Delta t}{\delta}r_k^-\right|\le\frac{\Delta t}{\delta}\|r\|_{L^\infty}$,
  $\left|\phi(t,x)-\phi(k\Delta t,x)\right|\le\|\partial_t\phi\|_{L^\infty}\Delta t$, and
  \eqref{lipschitzianita nella striscia} gives
  \begin{displaymath}
    \int_a^b\left|U^{h,\Delta t}(t,x)-U_{k}^-(x)\right|\wrt x\le C\Delta t\quad \text{ for }\quad
    t\in\left](k-1)\Delta t,k\Delta t\right[.
  \end{displaymath}
  Hence the inner integral is bounded by
  $C\Delta t$, and $|\mathcal{E}|\le C\,N\,\Delta t^2\le C\Delta t$.
  Inserting~\eqref{stima produzione entropia} and the estimate on
  $\mathcal{E}$ in~\eqref{bilancio entropia} gives the first inequality
  in~\eqref{entropy app inequality}. The second one was proved in Step~1.
\end{proof}

\section{Existence for fixed $\delta$ and zero relaxation limit}
\label{sec:3}

\subsection{The limit $h,\Delta t\to 0$}

The uniform $BV$ estimates and the regularity with respect to time allow
us to apply Helly's Theorem and take the limit as $h,\,\Delta t\to 0$.

\begin{theorem}
\label{existence solutions relaxation system}
    Fix $\delta>0$ and an initial datum $\bar U=(\bar v,\bar w)\in\mathcal{D}(\Gamma)$, and set
    $\bar\tau\coloneqq p^{-1}(\bar w-\bar v)$. For any sequences $h^\nu,\Delta t^\nu \to 0$ with
    $\Delta t^\nu\le\delta/2$ there exists a subsequence, still denoted by
    $h^\nu,\Delta t^\nu$, such that
    \begin{displaymath}
        \tau^\nu(t,\cdot)\coloneqq \tau^{h^{\nu},\Delta t^{\nu}}(t,\cdot),
        \quad
        v^\nu(t,\cdot)\coloneqq v^{h^{\nu},\Delta t^{\nu}}(t,\cdot),
        \quad
        w^\nu(t,\cdot)\coloneqq w^{h^{\nu},\Delta t^{\nu}}(t,\cdot)
    \end{displaymath}
    converge in $L^1_{loc} \left(\mathbb{R},\mathbb{R}\right)$ for every $t\ge 0$.
    The limits $\tau_\delta$, $v_\delta$ and $w_\delta$ satisfy the following properties,
    where $C$ denotes constants independent of $\delta$.
    \begin{enumerate}[a)]
    \item $v_\delta = v\left(\tau_\delta,w_\delta\right)$, $(v_\delta,w_\delta)$ takes values in
      $\mathbf{F}$, and $\tau_\delta(0,\cdot)=\bar\tau$, $w_\delta(0,\cdot)=\bar w$.
    \item $(\tau_\delta,w_\delta)$ is a weak solution to the ARZ system with
      relaxation~\eqref{sistema con rilassamento}. Moreover, for every entropy--entropy flux
      pair $(\eta,q)$ as in~\eqref{soluzione sistema entropia} with $\Phi''\ge0$ and every
      test function $\phi\in C^1_c \left(]0,+\infty[\times \mathbb{R}; \mathbb{R}\right)$,
      $\phi\ge 0$,
    \begin{equation}
    \label{entropy inequality delta}
    \begin{split}
      \int_\Omega \left[\eta\left(\tau_{\delta},w_{\delta}\right) \,\partial_t \phi +
      q\left(\tau_{\delta},w_{\delta}\right) \, \partial_x \phi
      +\frac{1}{\delta}\partial_w\eta\left(\tau_{\delta},w_{\delta}\right)\, r\left(v_{\delta},w_{\delta}\right)\, \phi\right]  \wrt t\wrt x
       &\ge 0,\\
      \int_\Omega \left[\eta\left(\tau_{\delta},w_{\delta}\right) \,\partial_t \phi +
      q\left(\tau_{\delta},w_{\delta}\right) \, \partial_x \phi
      \right]  \wrt t\wrt x
       &\ge 0.
    \end{split}
  \end{equation}
    \item For every $t,t_1,t_2\ge0$,
        \begin{equation}
        \label{eq:variazione totale limitata delta}
\begin{split}
        TV \left(v_\delta \left(t,\cdot\right)\right)
        + TV \left(w_\delta \left(t,\cdot\right)\right)
        &\le TV \left(\bar v\right)
        + TV \left(\bar w\right),\\
        TV \left(\tau_\delta \left(t,\cdot\right)\right)
        &\le C \left(TV \left(\bar v\right)+TV \left(\bar w\right)\right),
\end{split}
    \end{equation}
         \begin{equation}
         \label{lipschitzianita di tau delta}
         \int_{\mathbb{R}} \left|\tau_\delta(t_2,x)
         -\tau_\delta(t_1,x)\right|\wrt x
         \le C \left| t_2 - t_1\right|.
     \end{equation}
    \item For every $t,t_1,t_2\ge 0$ and $a < b$,
     \begin{equation}
         \label{lipschitzianita di v e w delta}
    \begin{split}
         \int_{a}^b \left|v_\delta(t_2,x)
         -v_\delta(t_1,x)\right|\wrt x
         &\le C\left(1 + \frac{b-a}{\delta}\right)\left| t_2 - t_1\right|,\\
         \int_{a}^b \left|w_\delta(t_2,x)
         -w_\delta(t_1,x)\right|\wrt x
         &\le C\left(1 + \frac{b-a}{\delta}\right) \left| t_2 - t_1\right|,
    \end{split}
     \end{equation}
     \begin{equation}
         \label{stima su r}
             \int_{a}^b \left|r\left(v_\delta,w_\delta\right) \left(t,x\right)\right|\wrt x
             \le C\,\delta + e^{-\frac{t}{\delta}}
             \int_{a}^b \left|r\left(\bar v,\bar w\right) \left(x\right)\right|\wrt x .
         \end{equation}
    \end{enumerate}
\end{theorem}

\begin{proof}
  \emph{Convergence.}
  By Lemma~\ref{variazione totale limitata}, the approximate
  solutions are uniformly bounded and have uniformly bounded total variation. By
  Lemma~\ref{lemma regolarita nel tempo}, $\tau^\nu$ is uniformly Lipschitz continuous in
  time with values in $L^1$. The functions $v^\nu$ and $w^\nu$ are Lipschitz continuous in
  time up to the error $C\left(1+\frac{b-a}{\delta}\right)\Delta t^\nu$, which vanishes as
  $\nu\to\infty$. Helly's Theorem on a countable dense set of times, a diagonal argument
  and these time estimates give a subsequence that converges in
  $L^1_{loc}\left(\mathbb{R},\mathbb{R}\right)$ for every $t\ge0$. Since the sequences are
  uniformly bounded, the dominated convergence theorem also gives convergence in
  $L^1_{loc}(\Omega)$.

  \emph{Proof of a), c) and the first part of d).} The relation
  $v^\nu=v\left(\tau^\nu,w^\nu\right)$ passes to the limit, and so does the constraint
  $(v^\nu,w^\nu)\in\mathbf{F}$, because $\mathbf{F}$ is closed. At $t=0$, the choice of
  $\bar U^{h}$ gives $\|\bar v^{h}-\bar v\|_{L^\infty}+\|\bar w^{h}-\bar w\|_{L^\infty}\le 2h$,
  so $w_\delta(0,\cdot)=\bar w$ and $\tau_\delta(0,\cdot)=\bar\tau$. The
  estimates~\eqref{eq:variazione totale limitata delta}--\eqref{lipschitzianita di v e w delta}
  follow from~\eqref{eq:variazione totale limitata}--\eqref{lipschitzianita di w}, by the
  lower semicontinuity of the total variation and since the term $\Delta t^\nu$ vanishes in
  the limit.

  \emph{Proof of b).} The functions $r$, $\eta$, $q$ and $\partial_w\eta$ are continuous and
  bounded on $\mathbf{F}$. Hence we can pass to the limit in~\eqref{approximate solutions
    estimates 1} and~\eqref{approximate solutions estimates 2}, where the right-hand side
  $\tilde C_\phi\Delta t^\nu/\delta$ vanishes, and $(\tau_\delta,w_\delta)$ is a weak
  solution to~\eqref{sistema con rilassamento}. In the same way, the first inequality
  in~\eqref{entropy app inequality} of Lemma~\ref{lemma disuguaglianza entropia} gives the
  first inequality in~\eqref{entropy inequality delta}, because
  $C(\phi)\left((h^\nu)^2+\Delta t^\nu\right)\to0$. The second one then follows
  from~\eqref{segno sorgente entropia} and $\phi\ge0$.

  \emph{Proof of~\eqref{stima su r}.} Drop the index $\nu$ and set
  \begin{displaymath}
    R(t)\coloneqq\int_a^b\left|r\left(v^{h,\Delta t},w^{h,\Delta t}\right)(t,x)\right|\wrt x,
    \qquad g_k\coloneqq R(k\Delta t-),\quad k\ge1 .
  \end{displaymath}
  Since $r$ is Lipschitz continuous on $\mathbf{F}$, \eqref{lipschitzianita nella striscia}
  gives a constant $C_1$, independent of $\delta$, such that $|R(t)-R(s)|\le C_1\Delta t$
  whenever $s,t$ belong to the same strip $\left[(k-1)\Delta t,k\Delta t\right[$, with
  $R(k\Delta t-)$ allowed in place of $R(t)$. By~\eqref{segno uguale},
  $R\left((k-1)\Delta t\right)=\left(1-\frac{\Delta t}{\delta}\right)g_{k-1}$ for $k\ge2$.
  Therefore
  \begin{displaymath}
    g_k\le R\left((k-1)\Delta t\right)+C_1\Delta t
    =\left(1-\frac{\Delta t}{\delta}\right)g_{k-1}+C_1\Delta t\quad(k\ge2),
    \qquad g_1\le R(0)+C_1\Delta t .
  \end{displaymath}
  Iterating, and using $1-x\le e^{-x}$, we get for every $k\ge1$
  \begin{displaymath}
    g_k\le C_1\Delta t\sum_{i=0}^{k-2}\left(1-\frac{\Delta t}{\delta}\right)^i
    +\left(1-\frac{\Delta t}{\delta}\right)^{k-1}g_1
    \le C_1\delta+e^{-\frac{(k-1)\Delta t}{\delta}}\left(R(0)+C_1\Delta t\right).
  \end{displaymath}
  Given $t\ge0$, let $k\coloneqq\left\lfloor t/\Delta t\right\rfloor+1$, so that
  $t\in\left[(k-1)\Delta t,k\Delta t\right[$ and $(k-1)\Delta t>t-\Delta t$. Then
  \begin{displaymath}
    R(t)\le g_k+C_1\Delta t
    \le C_1\delta+e^{\frac{\Delta t}{\delta}}\,e^{-\frac{t}{\delta}}\left(R(0)+C_1\Delta t\right)+C_1\Delta t .
  \end{displaymath}
  Finally, $R(0)=\int_a^b\left|r\left(\bar v^{h},\bar w^{h}\right)\right|\wrt x$ converges to
  $\int_a^b\left|r\left(\bar v,\bar w\right)\right|\wrt x$, because $r$ is Lipschitz
  continuous and $\bar U^h\to\bar U$ uniformly. Letting $\nu\to\infty$ and using the
  convergence in $L^1_{loc}$ at time $t$ proves~\eqref{stima su r} with $C=C_1$.
\end{proof}

\subsection{The zero relaxation limit}

Finally we prove the existence and the uniqueness of the relaxation limit.

\begin{theorem}
 \label{existence relaxation limit}
 For every $\delta>0$ let $\left(\tau_{\delta},w_{\delta}\right)$ be a weak
 solution to the ARZ system with relaxation~\eqref{sistema con rilassamento} obtained in
 Theorem~\ref{existence solutions relaxation system}, with initial datum
 $\left(\bar\tau,\bar w\right)$. Then, as $\delta\to0$,
 \begin{displaymath}
   \tau_\delta(t,\cdot)\to\tau(t,\cdot)\ \text{ for every } t\ge0,\qquad
   w_\delta(t,\cdot)\to f\left(\tau(t,\cdot)\right)\ \text{ for every } t>0,
 \end{displaymath}
 in $L^1_{loc}\left(\mathbb{R},\mathbb{R}\right)$, where $\tau$ is the unique Kru\v{z}kov
 entropy solution to the Cauchy problem~\eqref{problema cauchy rilassato}. In particular
 the limit does not depend on the subsequences chosen in
 Theorem~\ref{existence solutions relaxation system}.
\end{theorem}

\begin{proof}
  Let $\delta_\nu\to0$ be any sequence. We show that it has a subsequence along which the
  convergence holds, with a limit $\tau$ that is the Kru\v{z}kov solution
  to~\eqref{problema cauchy rilassato}. Since that solution is unique, the whole family
  converges.

  \emph{Convergence of $\tau_\delta$.} The bounds~\eqref{eq:variazione totale limitata
    delta} and~\eqref{lipschitzianita di tau delta} do not depend on $\delta$, and
  $\tau_\delta$ takes values in $\left[\check\tau,\hat\tau\right]$. By Helly's Theorem there
  is a subsequence, still denoted by $\delta_\nu$, such that $\tau_{\delta_\nu}(t,\cdot)$
  converges in $L^1_{loc}\left(\mathbb{R},\mathbb{R}\right)$ to a limit $\tau(t,\cdot)$ for
  every $t\ge0$. The same argument does not apply to $v_{\delta}$ and $w_\delta$,
  because the constants in~\eqref{lipschitzianita di v e w delta} depend on $\delta$.

  \emph{Convergence of $v_\delta$ and $w_\delta$.} Fix $t>0$ and $a<b$. By~\eqref{stima su r},
  \begin{displaymath}
    \int_a^b\left|r\left(v_{\delta_\nu},w_{\delta_\nu}\right)(t,x)\right|\wrt x
    \le C\delta_\nu+e^{-\frac{t}{\delta_\nu}}(b-a)\left\|r\right\|_{L^\infty(\mathbf{F})}\to0 .
  \end{displaymath}
  Since $r\left(v_\delta,w_\delta\right)=V\left(\tau_\delta\right)-v_\delta$ and $V$ is
  Lipschitz continuous on $\left[\check\tau,\hat\tau\right]$, we obtain
  \begin{displaymath}
    v_{\delta_\nu}(t,\cdot)=V\left(\tau_{\delta_\nu}(t,\cdot)\right)
    -r\left(v_{\delta_\nu},w_{\delta_\nu}\right)(t,\cdot)\to V\left(\tau(t,\cdot)\right),
  \end{displaymath}
  and then, by $w_\delta=v_\delta+p\left(\tau_\delta\right)$,
  \begin{displaymath}
    w_{\delta_\nu}(t,\cdot)\to V\left(\tau(t,\cdot)\right)+p\left(\tau(t,\cdot)\right)
    =f\left(\tau(t,\cdot)\right),
  \end{displaymath}
  both in $L^1_{loc}\left(\mathbb{R},\mathbb{R}\right)$. At $t=0$ this fails in general,
  since $w_\delta(0,\cdot)=\bar w$. All the functions are uniformly bounded, so by dominated
  convergence the three sequences also converge in $L^1_{loc}(\Omega)$.

  \emph{$\tau$ is a weak solution.} Passing to the limit in the weak formulation of the
  first equation in~\eqref{sistema con rilassamento} shows that $\tau$ is a weak solution
  to~\eqref{rilassato intro}. Moreover $\tau_\delta(0,\cdot)=\bar\tau$, and
  \eqref{lipschitzianita di tau delta} passes to the limit. Therefore
  $\int_{\mathbb{R}}\left|\tau(t,x)-\bar\tau(x)\right|\wrt x\le Ct$, and $\tau$ attains the
  initial datum in $L^1$.

  \emph{$\tau$ is the Kru\v{z}kov solution.} Fix $\Phi\in\mathcal{C}^2$ with $\Phi''\ge0$.
  The test functions in~\eqref{entropy inequality delta} are supported in $t>0$, so we can
  pass to the limit in its second inequality and obtain, in the sense of distributions,
 \begin{equation}
   \label{final entropy}
  \partial_{t}\eta\left(\tau,f\left(\tau\right)\right)
  +\partial_{x}q\left(\tau,f\left(\tau\right)\right)\le 0 .
\end{equation}
By~\eqref{soluzione sistema entropia}, using $f^{-1}\left(f(\tau)\right)=\tau$ and
$v\left(\tau,f(\tau)\right)=V(\tau)$,
\begin{displaymath}
  \eta\left(\tau,f\left(\tau\right)\right)=\int_{\hat
    \tau}^{\tau}\Phi'\left(V\left(\sigma\right)\right)\,\wrt \sigma,\qquad
  q\left(\tau,f\left(\tau\right)\right)=-\Phi\left(V\left(\tau\right)\right).
\end{displaymath}
Let now $E\in\mathcal{C}^{2}\left(\left[\check\tau,\hat\tau\right];\mathbb{R}\right)$ be any
convex function, and let $F$ be a corresponding entropy flux for~\eqref{rilassato intro},
that is $F'=-E'V'$. Choose
\begin{displaymath}
  \Phi\left(u\right)\coloneqq\int_{\check v}^{u}E'\left(V^{-1}\left(\omega\right)\right)\wrt \omega,
  \qquad u\in\left[\check v,\hat v\right].
\end{displaymath}
Since $V\in\mathcal{C}^1$ with $V'>0$, we have $\Phi\in\mathcal{C}^2$ and
$\Phi''=E''\left(V^{-1}\right)\left(V^{-1}\right)'\ge0$. Moreover
$\eta\left(\tau,f(\tau)\right)=E(\tau)-E(\hat\tau)$ and
$q\left(\tau,f(\tau)\right)=-\int_{\check\tau}^{\tau}E'(s)V'(s)\wrt s$, which coincide with $E$
and $F$ up to additive constants. Hence~\eqref{final entropy} becomes
\begin{displaymath}
  \partial_{t}E\left(\tau\right)+\partial_{x}F\left(\tau\right)\le0
\end{displaymath}
for every convex entropy--entropy flux pair $(E,F)$ of class $\mathcal{C}^2$. By a standard
approximation, the same holds for the Kru\v{z}kov pairs
$E(\tau)=|\tau-k|$, $F(\tau)=-\textnormal{sgn}(\tau-k)\left(V(\tau)-V(k)\right)$,
$k\in\mathbb{R}$. Together with the initial condition, this shows that $\tau$ is the
Kru\v{z}kov entropy solution to~\eqref{problema cauchy rilassato}, which is unique.
\end{proof}

\paragraph{Acknowledgments:} The first author was supported by the
INdAM-GNAMPA 2025 project \emph{``Modelli di traffico, di biologia e
  di dinamica dei gas basati su sistemi di equazioni iperboliche''}
and by the PRIN~2022 project \emph{Modeling, Control and Games through
  Partial Differential Equations} (D53D23005620006), funded by the
European Union - Next Generation EU.

\section*{Disclosure on AI Use}
The authors used Claude (Anthropic) to improve the English language of the
manuscript, to help revise the wording of the abstract and the introduction,
and to assist in searching for relevant literature. All AI-assisted text was
reviewed and edited by the authors, and all cited works were read by the
authors. No AI tool was used to generate the mathematical results.
The authors assume responsibility for all content.

\printbibliography

\end{document}